%% file: Target_of_graph_families.tex
\documentclass[11pt,a4paper]{article}
\usepackage[margin=25mm]{geometry}
\usepackage[T1]{fontenc}
\usepackage{lmodern,microtype,amsmath,amssymb,amsthm,tikz}
\usepackage{aliascnt}
\usepackage[hidelinks]{hyperref}
\usepackage[nameinlink,noabbrev]{cleveref}
\crefname{known}{theorem}{theorems}
\Crefname{known}{Theorem}{Theorems}
\newtheorem{theorem}{Theorem}
\crefname{lemma}{lemma}{lemmas}
\newaliascnt{lemma}{theorem}
\newtheorem{lemma}[lemma]{Lemma}
\aliascntresetthe{lemma}
\crefname{corollary}{corollary}{corollaries}
\newaliascnt{corollary}{theorem}
\newtheorem{corollary}[corollary]{Corollary}
\aliascntresetthe{corollary}
\crefname{proposition}{proposition}{propositions}
\newaliascnt{proposition}{theorem}
\newtheorem{proposition}[proposition]{Proposition}
\aliascntresetthe{proposition}
\newtheorem{known}{Theorem}

\newcommand{\posloop}{\circ}
\newcommand{\DS}{\mathrm{DS}}
\usepackage[normalem]{ulem}

\usepackage[outline]{contour}

\newcommand{\ra}{\rightarrow}

\usepackage{booktabs}
\newcommand{\SPC}[1]{\widehat{\mathrm{SPC}}(#1)}
\newcommand{\one}{\mathbf 1}
\title{Universal targets for two-edge-coloured\\and signed planar graphs}
\author{Cyril Pujol\thanks{Université Paris Cité, CNRS, IRIF, F-75013, Paris, France.
\href{mailto:cpujol@irif.fr}{\texttt{cpujol@irif.fr}}}}
\date{}
\usetikzlibrary{arrows.meta,calc}
\begin{document}
\maketitle
\vspace{-2.6em}
\begin{abstract}
We improve the upper bound on the chromatic number of two-edge-coloured
planar graphs from $80$ to $32$. Our proof is simple. By subdividing
each edge once and applying a homomorphism theorem for the signed
projective $5$-cube, we show that every signed planar graph admits a
homomorphism to a fixed signed complete graph on $16$ vertices,
improving the previous bound of $40$. We obtain two corollaries from
this construction. The first is the $32$-colour bound for two-edge-coloured
planar graphs. The second lowers the upper bound on the inversion
diameter of planar graphs from eight to six, matching the known lower
bound.
\end{abstract}

\section{Introduction}
The Four Colour Theorem~\cite{ah,ahk} states that every planar graph
admits a proper colouring with four colours. Equivalently, this can be stated as every planar graph admitting a homomorphism to the complete graph $K_4$. When graphs hold additional information on their edges, the best universal homomorphism targets must grow to accommodate all adjacency possibilities.

Suppose, for instance, that each edge is red or blue. We now ask for
a proper colouring of the vertices such that all edges between any
two colour classes have the same colour. If instead we direct each
edge, we ask that all arcs between any two classes go in the same
direction. In either case we seek a small target that works for
every planar graph, whatever the edge colours or directions.

In a \emph{signed graph}, each edge carries a sign, positive or negative.
We may choose a vertex and reverse the signs of all its incident
edges. This operation is called \emph{switching}. We may switch at
any number of vertices before asking that all edges between two
colour classes have the same sign. Switching preserves the parity
of the number of negative edges on every cycle.

Borodin~\cite{bor} proved that every planar graph has an acyclic
five-colouring, in which any two colour classes induce a forest.
Raspaud and Sopena~\cite{rs} and Alon and Marshall~\cite{am} used this
theorem to obtain the bounds below for orientations and edge colours,
respectively. On each bichromatic forest, encode the edge colours
(or directions relative to the order of the classes) by bits. Starting
at a root, assign a bit to each vertex so that the two endpoint bits
sum to the edge bit modulo two. Each vertex records its colour and
four bits, giving $5\cdot 2^4=80$ possibilities. Complementing the
four bits switches the vertex, so $40$ suffice for signed
graphs~\cite{ops}.

\begin{center}
\begin{tabular}{@{}lccc@{}}
\toprule
Planar graphs & Lower bound & Acyclic colouring & New upper bound\\
\midrule
Signed & $10$ \cite{nrs} & $40$ & $16$\\
Two-edge-coloured & $20$ \cite{mon} & $80$ & $32$\\
Oriented & $18$ \cite{marshall} & $80$ & $\leq 56$ (forthcoming)\\
\bottomrule
\end{tabular}
\end{center}

Ochem, Pinlou and Sen~\cite{ops} showed that there is only one possible
signed universal target of order $10$ up to switching and isomorphism.
Bensmail, Nandi, Roy and Sen~\cite[Conjecture~4.2]{bnrs} conjectured that
this target is universal. Bensmail et al.~\cite{bdnpss} showed that its
double switch graph is the only possible universal target of order $20$
for two-edge-coloured planar graphs, up to isomorphism.

We obtain the first two upper bounds in the last column by subdividing each edge once and
applying a homomorphism theorem for signed bipartite planar graphs.
The oriented case requires a different argument. In forthcoming work
we will show that the oriented chromatic number of planar graphs is at
most $56$.

\section{Two notions of coloring}
A \emph{plane} graph
is a planar graph with a fixed embedding in the plane.

In this paper, we will consider two classes of graphs with additional edge information.
\begin{itemize}

\item A \emph{2-edge-colored graph} $(G,c)$ is a graph in which each edge
is either blue or red. We write $c:E(G)\ra\{0,1\}$, with $0$ for blue
and $1$ for red.

\item A \emph{signed graph} is a 2-edge-colored graph considered up to
switching. Switching at a vertex interchanges the colors of all edges
incident to it. We use a signature $\sigma:E(G)\ra\{-1,1\}$, with
$+1$ for positive edges (blue) and $-1$ for negative edges (red).
We denote signed graphs by $(G,\sigma)$ or $\widehat G$ when $\sigma$ is unspecified.
\end{itemize}

The sign of a walk is the product of the signs of its edges, counted
with multiplicity. Switching preserves the sign of a closed walk,
since each visit to a vertex contributes two factors of the same sign.

Given a signed graph $\widehat G=(G,\sigma)$ without loops,
we define its \emph{double switch graph} $\DS(\widehat G)$ as follows
(see~\cite{bg,ops}). Replace each vertex $u$ by two vertices
$u_1$ and $u_{-1}$. For each edge $uv$ of $G$, add the four edges
$u_\alpha v_\beta$, where $\alpha,\beta\in\{-1,1\}$ with sign $\alpha\beta\sigma(uv)$.
Choosing $u_{-1}$ instead of $u_1$ thus has exactly the same effect
as switching at $u$.

\begin{figure}[!ht]
\centering
\input{figures/double-switch}
\caption{A negative four-cycle and its double switch graph.
The outer square corresponds to choosing copy $1$ at every vertex.
Positive edges are solid blue and negative edges are dashed red.}\label{ds}
\end{figure}
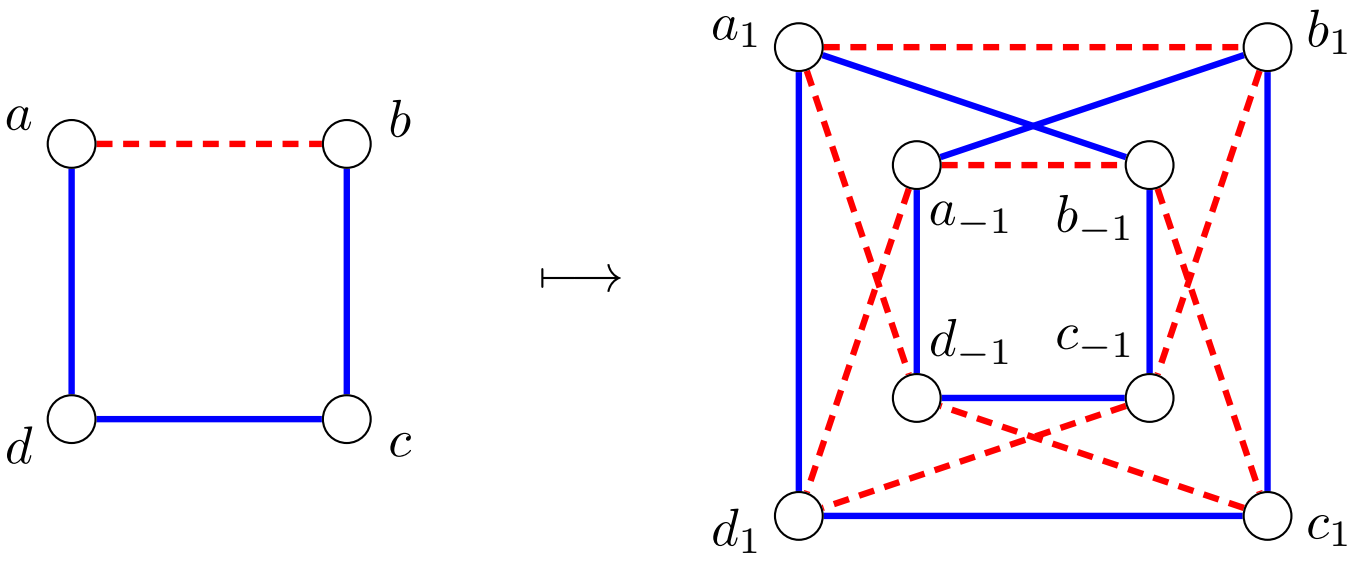

A \emph{homomorphism} from $G$ to $H$, denoted $G \ra H$, is a function
$f\colon V(G)\to V(H)$ that preserves adjacency. When the edges
carry additional information, the homomorphism must also preserve
that information in the following sense.
\begin{itemize}
\setlength{\itemsep}{2pt}
\item For a \emph{2-edge-colored graph} $(G,c)$, a homomorphism to $(H,c')$ must satisfy $c'(f(u)f(v))=c(uv)$
on every edge $uv$.
\item For a \emph{signed graph} $(G,\sigma)$, a homomorphism to $(H,\tau)$ must preserve signs after switching at some
vertices of $G$~\cite{guenin,nrs}. Equivalently, there is a function
$\varepsilon\colon V(G)\to\{+1,-1\}$ such that
\[
 \tau(f(u)f(v))=\varepsilon(u)\sigma(uv)\varepsilon(v)
 \qquad(uv\in E(G)).
\]
We switch precisely where $\varepsilon(v)=-1$.
\end{itemize}

The double switch graph relates the two notions of homomorphism~\cite{bg,ops}.
Let $c$ be the coloring corresponding to the signature $\sigma$: $\sigma(e)=(-1)^{c(e)}$. Then
\[
 (G,\sigma)\ra\widehat T
 \quad\Longleftrightarrow\quad
 (G,c)\ra\DS(\widehat T).
\]
Indeed, a signed homomorphism $f$ with switching function $\varepsilon$
gives the color-preserving homomorphism $v\mapsto f(v)_{\varepsilon(v)}$.
Conversely, the copy chosen at each vertex gives the switching function.

We write $\chi_2$ and $\chi_s$ for the minimum orders of targets for
2-edge-colored and signed graphs, respectively. We write $\chi_s^\posloop$
when positive loops are allowed in the signed target.
For a family of graphs we take the supremum over all instances.
For the class $\mathcal P$ of planar graphs this equals the minimum
order of a universal target.

\section{Sixteen signed colours}
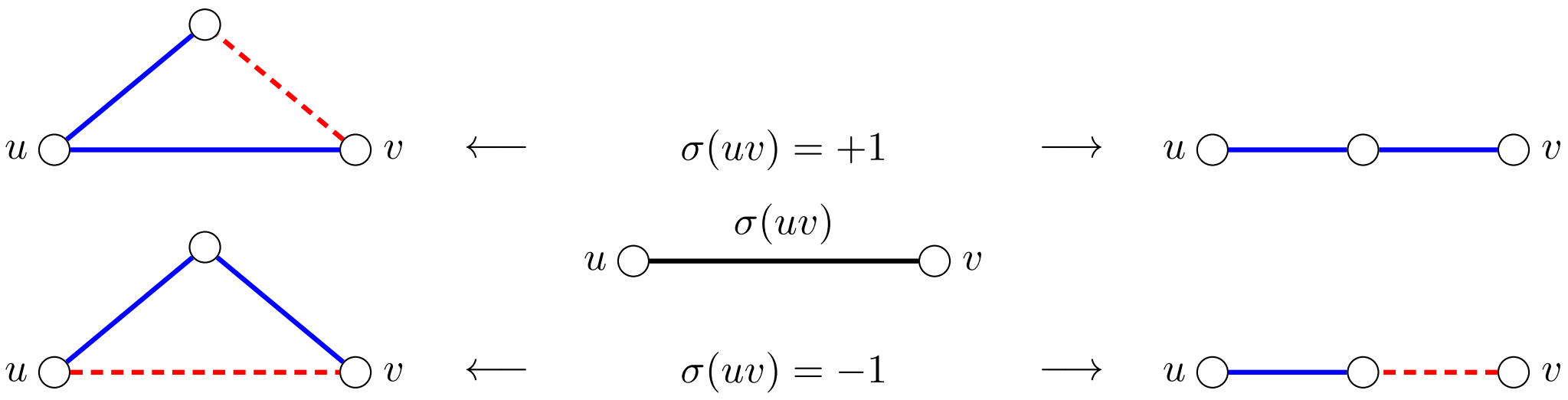
\begin{figure}[!ht]
\centering
\input{figures/reductions}
\caption{The black edge $uv$ may be positive (top row) or negative
(bottom row). On the left we complete it to a negative triangle.
On the right we subdivide it, preserving its sign.}\label{reductions}
\end{figure}

\begin{proposition}\label{double}
For the family of planar graphs,
\[
 \chi_2(\mathcal P)\le2\chi_s(\mathcal P)=2\chi_s^\posloop(\mathcal P).
\]
\end{proposition}
\begin{proof}
Let $\widehat T$ be a smallest universal target for signed planar graphs. By the fundamental property of the double switch graph, $\DS(\widehat T)$ must be a universal target for 2-edge-colored planar graphs. Since $|V(\DS(\widehat T))| = 2|V(\widehat T)|$, this proves the inequality.

It remains to show that allowing positive loops does not decrease the
number of colors needed for signed planar graphs. For any loopless signed graph $\widehat T$, write
$\widehat T^\posloop$ for the graph obtained by
adding a positive loop at each vertex. We show that if $\widehat T^\posloop$ is universal, then so is
$\widehat T$. Given a signed planar
graph $(G,\sigma)$, add for each edge $uv$ a new vertex adjacent to
$u$ and $v$, choosing the signs of the two new edges so that the
triangle is negative (\Cref{reductions}, left). The resulting graph
is still planar and hence admits a homomorphism to $\widehat T^\posloop$.

If $u$ and $v$ had the same image, the triangle would be sent to a
positive loop followed by a walk of length two returning to its
starting vertex. This closed walk is positive, a contradiction.
Restricting the homomorphism to the original vertices therefore gives
a homomorphism from $(G,\sigma)$ to $\widehat T$.
\end{proof}

We denote the signed projective cube of dimension $n$ by $\SPC{n}$.
For $n\ge 2$ its vertices are complementary pairs $[x]=\{x,\bar x\}$
of binary words of length $n+1$, where $\bar x=x+\one$.
Choose one representative per pair. Join representatives at Hamming
distance one positively and at distance $n$ negatively. Changing a
representative switches its vertex. We use $\SPC{5}$. Complementary
words of length six have weights of the same parity. Since adjacent
pairs have opposite parity, this gives a bipartition. A negative
closed walk lifts in the ordinary
six-cube as a walk between $x$ and $\bar x$, since each negative step changes the
choice of representative. Hence its length is at least six.

\begin{known}[{\cite{pc,dkk}}]\label{cube}
Every signed bipartite planar graph with no negative cycle of length
less than six admits a signed homomorphism to $\SPC{5}$.
\end{known}
This is the six-join case of the equivalence of Naserasr, Rollov\'a
and Sopena~\cite{pc}, using the packing theorem of Dvo\v r\'ak,
Kawarabayashi and Kr\'al'~\cite{dkk}.

Join two vertices of $\SPC{5}$ if they are at distance two and give
the resulting edge the sign of a two-step path between them.
Two such paths of opposite signs would give a negative closed walk
of length four. Thus the sign is well defined. The resulting signed
graph $\widehat Q$ has two complete components of order $16$, one for
each parity. Indeed, representatives of distinct pairs of the same
parity are at distance two or four, giving a positive or a negative
edge, respectively. Let $\widehat S$ be the odd component. Allowing
backtracks adds a positive loop at each vertex of $\widehat S$,
giving $\widehat S^\posloop$.

\begin{figure}[!ht]
\centering
\begin{minipage}[c]{.49\linewidth}\centering
\input{figures/SPC5}
\end{minipage}\hfill
\begin{minipage}[c]{.49\linewidth}\centering
\input{figures/S}
\end{minipage}
\caption{$\SPC{5}$ (left) and $\widehat S$ (right). On the left, the solid blue edges form
the $5$-cube. The dashed red edges join opposite vertices of the cube.
For clarity, we show only seven of the sixteen negative edges.
The sixteen white vertices on the left form one part of the bipartition and are the vertices of $\widehat S$ on the right. Since $\widehat S$ is a clique, we only draw the negative edges.}\label{cube-square}
\end{figure}
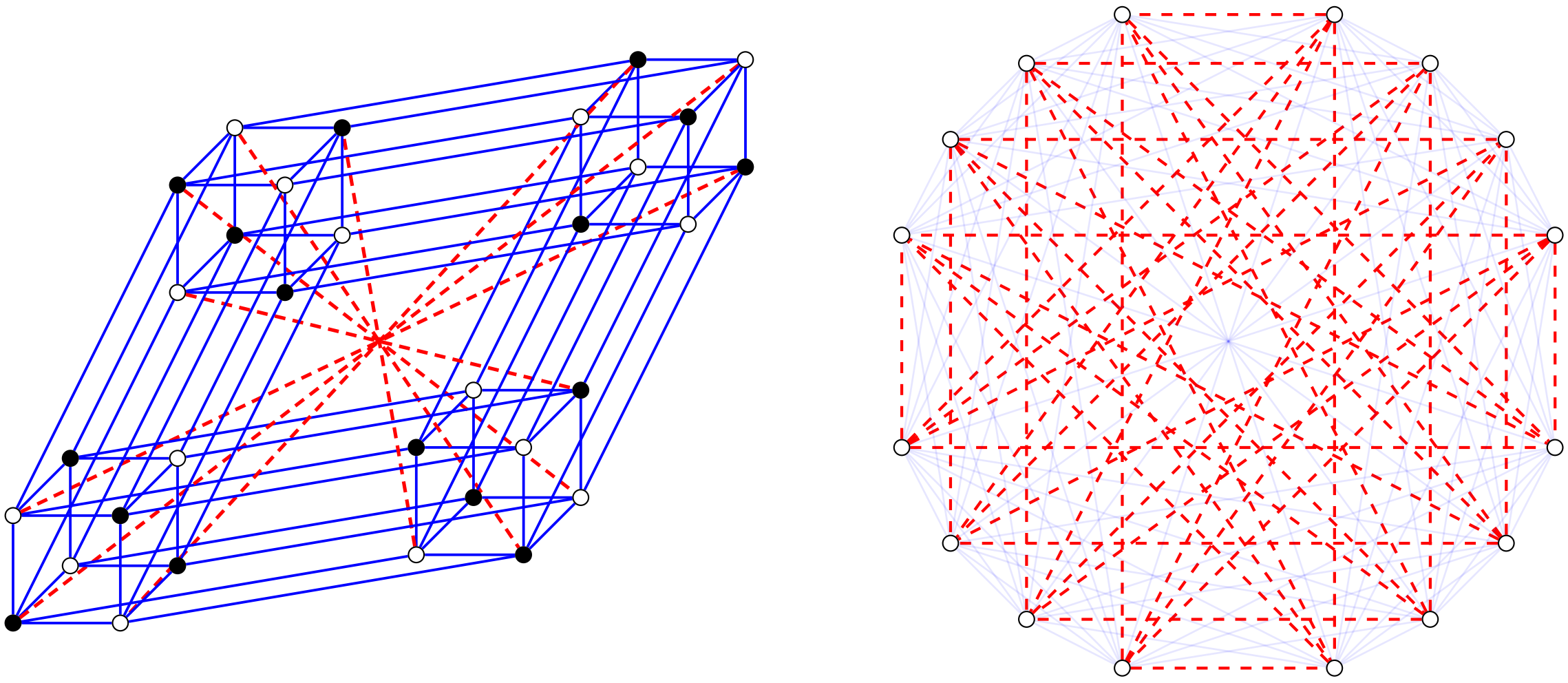

\begin{theorem}\label{signed}
Every signed planar graph admits a signed homomorphism to $\widehat S^\posloop$.
\end{theorem}
\begin{proof}
We may work one connected component at a time. Subdivide each edge
of the signed planar graph $(G,\sigma)$ once, choosing the signs of
the two new edges so that their product is the sign of the original
edge (\Cref{reductions}, right). This gives a bipartite planar graph.
Each cycle has length at least six since it comes from a cycle of $G$.

Apply \Cref{cube}. All original vertices lie in the same part of the
subdivision, so their images have the same parity. Translation by a
unit vector exchanges the two parts of $\SPC{5}$ up to switching.
We may therefore assume that the images lie in $\widehat S^\posloop$.
On the path replacing $uv$, the switch at the subdivision vertex
cancels, leaving the sign $\varepsilon(u)\sigma(uv)\varepsilon(v)$.
Restricting the homomorphism and the switches to the original vertices
gives the desired homomorphism, even if the two ends have the same image.
\end{proof}

\begin{corollary}\label{distance}
Every signed planar graph admits a signed homomorphism to $\widehat S$.

Every two-edge-coloured planar graph $(G,c)$ maps to $D=\DS(\widehat S)$ of order $32$.
\end{corollary}
\begin{proof}
The first assertion follows from the loop argument in \Cref{double}.
For the second, take the component on the odd words in
\Cref{cube-square}. The two copies of $[x]$ in $D$ are $x$ and
$\bar x$. Complementing one end exchanges distances two and four.
Thus a coloring of $(G,c)$ by $D$ assigns each vertex an odd word
$x_v$ of length six with Hamming distances
\begin{equation}\label{metric}
 d(x_u,x_v)=2+2c(uv)\qquad(uv\in E(G)).
\end{equation}
\end{proof}

\section{Consequences}

\paragraph{Excluding a $K_5$ minor.}
We extend \Cref{distance} to $K_5$-minor-free graphs using the argument
of Bensmail et al.~\cite[Section~4]{bnrs} for the conjectured target
of order $10$.

The \emph{Wagner graph} $V_8$ is obtained from a cycle of length eight
by joining each vertex to the opposite vertex. A \emph{clique-sum}
of two graphs is obtained by identifying a clique of one graph with a
clique of the same order in the other graph. We may then delete any
of the edges of the common clique.

\begin{known}[Wagner~\cite{wagner}]\label{wagner}
A graph has no $K_5$ minor if and only if it can be obtained from
planar graphs and copies of $V_8$ by taking clique-sums along cliques
of order at most three.
\end{known}

\begin{lemma}\label{symmetry}
Every color-preserving isomorphism between two cliques of $D$ of order
at most three extends to an automorphism of $D$.
\end{lemma}
\begin{proof}
By inspection, using permutations of the six coordinates and translations
by words of even weight.
\end{proof}

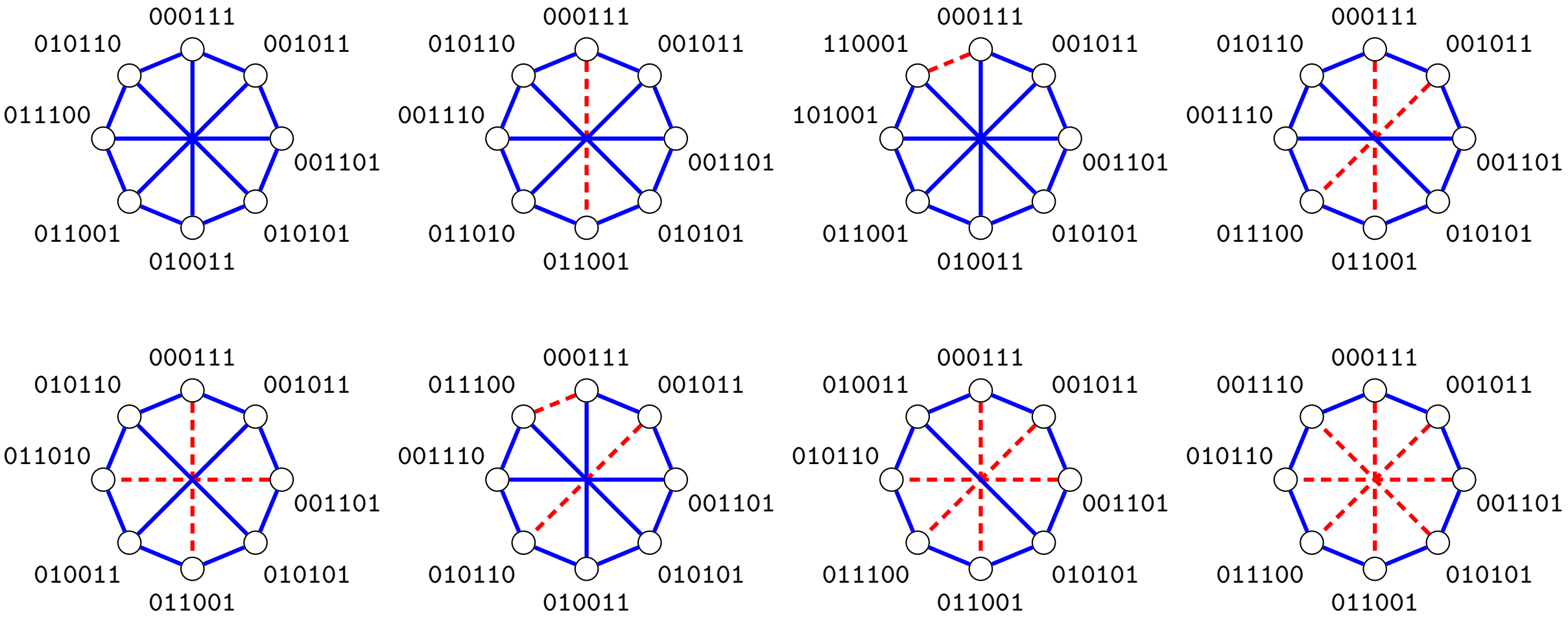
\begin{figure}[!htb]
\centering
\input{figures/wagner}
\caption{The eight edge colorings of the Wagner graph up to switching
and symmetry. The words at the ends of a solid blue edge differ in
two positions and those at the ends of a dashed red edge differ in four.
Every word has weight three.}\label{fig:wagner}
\end{figure}

\begin{proposition}\label{minor}
Every two-edge-colored graph with no $K_5$ minor admits a homomorphism
to $D$. Consequently, every signed graph in this class admits a
homomorphism to $\widehat S$.
\end{proposition}
\begin{proof}
By \Cref{symmetry}, we can combine two colorings by $D$ along a
clique of order at most three. Indeed, give any deleted clique edges
the same colors in both graphs, then compose one coloring with an
automorphism of $D$ so that the two colorings agree on the common clique.

By \Cref{distance} and \Cref{wagner}, it remains to show that we can
color $V_8$ by $D$ for any choice of its edge colors. As in the proof of
\Cref{distance}, switching at a vertex amounts to complementing its
word in $D$. Up to automorphisms of $V_8$ and switching, there are
eight edge colorings. \Cref{fig:wagner} gives a homomorphism to $D$
for each of them.
\end{proof}

\newpage
\paragraph{Inversion diameter.}
An inversion of $X\subseteq V(G)$ reverses every arc with both ends
in $X$. The inversion diameter of $G$ is the maximum, over two
orientations, of the minimum number of inversions taking one to the
other~\cite{inv}. Wang and Yang~\cite{upper} obtained the planar upper
bound 8. Arana et al.~\cite{lower} used two-edge-colored
homomorphisms to study inversion diameter and constructed a planar
graph requiring at least 6.

\begin{theorem}
Planar graphs and $K_5$-minor-free graphs both have maximum inversion diameter six.
\end{theorem}
\begin{proof}
Consider two orientations of a $K_5$-minor-free graph $G$. Color an
edge red if the two orientations disagree on it and blue otherwise.

Following Havet, H\"orsch and Rambaud~\cite{inv}, we encode six sets
of vertices by assigning to each vertex a binary word of length six. A 1 in position $i$ means that the vertex
belongs to the $i$th set. Inverting the six sets reverses each edge
once for each position in which both endpoints have a 1. We therefore
want these words to have an even number of 1s in common on blue
edges and an odd number on red edges.

Let $D'$ be obtained from $D$ by keeping the same vertices and edges
and coloring the edges according to this rule. By inspection, $D$ and
$D'$ are switching equivalent. It suffices to switch at all vertices
of Hamming weight one or five. Since these vertices come in complementary
pairs, exchanging the two words in each such pair gives a color-preserving isomorphism
from $D$ to $D'$.

By \Cref{minor}, our two-edge-colored graph thus admits a homomorphism
to $D'$. The six sets encoded by the images of the vertices give the
desired inversions.

The planar example of Arana et al.~\cite{lower} gives equality for
both classes.
\end{proof}

\paragraph{Use of AI.}
The initial idea of the proof was suggested by AI. The proof was
subsequently simplified and written by the author, with assistance
from AI in reviewing the arguments and the presentation.\\
AI used : ChatGPT-6.3

\clearpage
\begingroup
\small
\bibliographystyle{plainurl}
\bibliography{Target_of_graph_families}
\endgroup
\end{document}

%% file: figures/double-switch.tex
\pgfdeclarelayer{background}
\pgfdeclarelayer{edgelayer}
\pgfdeclarelayer{nodelayer}
\pgfsetlayers{background,edgelayer,nodelayer,main}

\definecolor{graphstyle0}{HTML}{0000ff}
\definecolor{graphstyle3}{HTML}{ff0000}
\tikzset{vertex_label/.style={inner sep=0pt}}
\tikzset{vertex_0/.style={circle, draw=black, fill=white, line width=0.4pt, minimum size=3.16mm, inner sep=0pt}}
\tikzset{vertex_1/.style={circle, draw=black, fill=white, line width=0.4pt, minimum size=3.16mm, inner sep=0pt}}
\tikzset{vertex_4/.style={draw=none, fill=none, draw=none, fill=none, line width=0mm, minimum size=0mm, inner sep=0pt}}
\tikzset{edge_0/.style={draw=graphstyle0, line width=1.2pt, opacity=1, solid, fill=none}}
\tikzset{edge_1/.style={draw=graphstyle3, line width=1.2pt, opacity=1, densely dashed, fill=none}}

\begin{tikzpicture}[scale=1]
  \begin{pgfonlayer}{nodelayer}
    \node[style=vertex_0] (v0) at (-0.91,0.91) {};
    \node[style=vertex_4, vertex_label, text=black] (v1) at (-1.26,1.08) {\small $a$};
    \node[style=vertex_0] (v2) at (3.9,1.55) {};
    \node[style=vertex_4, vertex_label, text=black] (v3) at (3.49,1.65) {\small $a_1$};
    \node[style=vertex_1] (v4) at (4.68,0.77) {};
    \node[style=vertex_4, vertex_label, text=black] (v5) at (5.04,0.41) {\small $a_{-1}$};
    \node[style=vertex_0] (v6) at (0.91,0.91) {};
    \node[style=vertex_4, vertex_label, text=black] (v7) at (1.26,1.08) {\small $b$};
    \node[style=vertex_0] (v8) at (7,1.55) {};
    \node[style=vertex_4, vertex_label, text=black] (v9) at (7.41,1.65) {\small $b_1$};
    \node[style=vertex_1] (v10) at (6.22,0.77) {};
    \node[style=vertex_4, vertex_label, text=black] (v11) at (5.86,0.41) {\small $b_{-1}$};
    \node[style=vertex_0] (v12) at (0.91,-0.91) {};
    \node[style=vertex_4, vertex_label, text=black] (v13) at (1.26,-1.08) {\small $c$};
    \node[style=vertex_0] (v14) at (7,-1.55) {};
    \node[style=vertex_4, vertex_label, text=black] (v15) at (7.41,-1.65) {\small $c_1$};
    \node[style=vertex_1] (v16) at (6.22,-0.77) {};
    \node[style=vertex_4, vertex_label, text=black] (v17) at (5.86,-0.41) {\small $c_{-1}$};
    \node[style=vertex_0] (v18) at (-0.91,-0.91) {};
    \node[style=vertex_4, vertex_label, text=black] (v19) at (-1.26,-1.08) {\small $d$};
    \node[style=vertex_0] (v20) at (3.9,-1.55) {};
    \node[style=vertex_4, vertex_label, text=black] (v21) at (3.49,-1.65) {\small $d_1$};
    \node[style=vertex_1] (v22) at (4.68,-0.77) {};
    \node[style=vertex_4, vertex_label, text=black] (v23) at (5.04,-0.41) {\small $d_{-1}$};
    \node[style=vertex_4, vertex_label, text=black] (v24) at (2.46,0) {\small $\longmapsto$};
  \end{pgfonlayer}
  \begin{pgfonlayer}{background}
  \end{pgfonlayer}
  \begin{pgfonlayer}{edgelayer}
    \draw[style=edge_1] (v0) to (v6);
    \draw[style=edge_0] (v0) to (v18);
    \draw[style=edge_1] (v2) to (v8);
    \draw[style=edge_0] (v2) to (v10);
    \draw[style=edge_0] (v2) to (v20);
    \draw[style=edge_1] (v2) to (v22);
    \draw[style=edge_0] (v4) to (v8);
    \draw[style=edge_1] (v4) to (v10);
    \draw[style=edge_1] (v4) to (v20);
    \draw[style=edge_0] (v4) to (v22);
    \draw[style=edge_0] (v6) to (v12);
    \draw[style=edge_0] (v8) to (v14);
    \draw[style=edge_1] (v8) to (v16);
    \draw[style=edge_1] (v10) to (v14);
    \draw[style=edge_0] (v10) to (v16);
    \draw[style=edge_0] (v12) to (v18);
    \draw[style=edge_0] (v14) to (v20);
    \draw[style=edge_1] (v14) to (v22);
    \draw[style=edge_1] (v16) to (v20);
    \draw[style=edge_0] (v16) to (v22);
  \end{pgfonlayer}
\end{tikzpicture}

%% file: figures/reductions.tex
\pgfdeclarelayer{background}
\pgfdeclarelayer{edgelayer}
\pgfdeclarelayer{nodelayer}
\pgfsetlayers{background,edgelayer,nodelayer,main}

\definecolor{graphstyle0}{HTML}{0000ff}
\definecolor{graphstyle3}{HTML}{ff0000}
\tikzset{vertex_label/.style={inner sep=0pt}}
\tikzset{vertex_0/.style={circle, draw=black, fill=white, line width=0.4pt, minimum size=2.65mm, inner sep=0pt}}
\tikzset{vertex_4/.style={draw=none, fill=none, draw=none, fill=none, line width=0mm, minimum size=0mm, inner sep=0pt}}
\tikzset{edge_0/.style={draw=graphstyle0, line width=1.2pt, opacity=1, solid, fill=none}}
\tikzset{edge_1/.style={draw=graphstyle3, line width=1.2pt, opacity=1, densely dashed, fill=none}}
\tikzset{edge_2/.style={draw=black, line width=1.2pt, opacity=1, solid, fill=none}}

\begin{tikzpicture}[scale=1]
  \begin{pgfonlayer}{nodelayer}
    \node[style=vertex_0] (v0) at (5,0) {};
    \node[style=vertex_0] (v1) at (7.6,0) {};
    \node[style=vertex_4, vertex_label, text=black] (v2) at (4.67,0) {\small $u$};
    \node[style=vertex_4, vertex_label, text=black] (v3) at (7.93,0) {\small $v$};
    \node[style=vertex_4, vertex_label, text=black] (v4) at (6.3,0.32) {\small $\sigma(uv)$};
    \node[style=vertex_0] (v5) at (0,0.96) {};
    \node[style=vertex_0] (v6) at (2.6,0.96) {};
    \node[style=vertex_4, vertex_label, text=black] (v7) at (-0.33,0.96) {\small $u$};
    \node[style=vertex_4, vertex_label, text=black] (v8) at (2.93,0.96) {\small $v$};
    \node[style=vertex_0] (v9) at (1.3,2.04) {};
    \node[style=vertex_0] (v10) at (10,0.96) {};
    \node[style=vertex_0] (v11) at (12.6,0.96) {};
    \node[style=vertex_4, vertex_label, text=black] (v12) at (9.67,0.96) {\small $u$};
    \node[style=vertex_4, vertex_label, text=black] (v13) at (12.93,0.96) {\small $v$};
    \node[style=vertex_0] (v14) at (11.3,0.96) {};
    \node[style=vertex_4, vertex_label, text=black] (v15) at (3.82,0.96) {\small $\longleftarrow$};
    \node[style=vertex_4, vertex_label, text=black] (v16) at (8.78,0.96) {\small $\longrightarrow$};
    \node[style=vertex_4, vertex_label, text=black] (v17) at (6.3,0.96) {\small $\sigma(uv)=+1$};
    \node[style=vertex_0] (v18) at (0,-0.96) {};
    \node[style=vertex_0] (v19) at (2.6,-0.96) {};
    \node[style=vertex_4, vertex_label, text=black] (v20) at (-0.33,-0.96) {\small $u$};
    \node[style=vertex_4, vertex_label, text=black] (v21) at (2.93,-0.96) {\small $v$};
    \node[style=vertex_0] (v22) at (1.3,0.12) {};
    \node[style=vertex_0] (v23) at (10,-0.96) {};
    \node[style=vertex_0] (v24) at (12.6,-0.96) {};
    \node[style=vertex_4, vertex_label, text=black] (v25) at (9.67,-0.96) {\small $u$};
    \node[style=vertex_4, vertex_label, text=black] (v26) at (12.93,-0.96) {\small $v$};
    \node[style=vertex_0] (v27) at (11.3,-0.96) {};
    \node[style=vertex_4, vertex_label, text=black] (v28) at (3.82,-0.96) {\small $\longleftarrow$};
    \node[style=vertex_4, vertex_label, text=black] (v29) at (8.78,-0.96) {\small $\longrightarrow$};
    \node[style=vertex_4, vertex_label, text=black] (v30) at (6.3,-0.96) {\small $\sigma(uv)=-1$};
  \end{pgfonlayer}
  \begin{pgfonlayer}{background}
  \end{pgfonlayer}
  \begin{pgfonlayer}{edgelayer}
    \draw[style=edge_2] (v0) to (v1);
    \draw[style=edge_0] (v5) to (v9);
    \draw[style=edge_0] (v5) to (v6);
    \draw[style=edge_1] (v6) to (v9);
    \draw[style=edge_0] (v10) to (v14);
    \draw[style=edge_0] (v11) to (v14);
    \draw[style=edge_0] (v18) to (v22);
    \draw[style=edge_1] (v18) to (v19);
    \draw[style=edge_0] (v19) to (v22);
    \draw[style=edge_0] (v23) to (v27);
    \draw[style=edge_1] (v24) to (v27);
  \end{pgfonlayer}
\end{tikzpicture}

%% file: figures/SPC5.tex
\pgfdeclarelayer{background}
\pgfdeclarelayer{edgelayer}
\pgfdeclarelayer{nodelayer}
\pgfsetlayers{background,edgelayer,nodelayer,main}

\definecolor{graphstyle0}{HTML}{0000ff}
\definecolor{graphstyle2}{HTML}{ff0000}
\tikzset{vertex_0/.style={circle, draw=black, fill=white, line width=0.4pt, minimum size=1.5mm, inner sep=0pt}}
\tikzset{vertex_2/.style={circle, draw=black, fill=black, line width=0.4pt, minimum size=1.5mm, inner sep=0pt}}
\tikzset{edge_0/.style={draw=graphstyle0, line width=0.25mm, opacity=1, solid, fill=none}}
\tikzset{edge_1/.style={draw=graphstyle2, line width=0.34mm, opacity=1, densely dashed, fill=none}}

\begin{tikzpicture}[scale=1.1]
  \begin{pgfonlayer}{nodelayer}
    \node[style=vertex_2] (v0) at (-0.445,1.956) {};
    \node[style=vertex_0] (v1) at (-1.882,-0.93) {};
    \node[style=vertex_0] (v2) at (3.077,2.551) {};
    \node[style=vertex_2] (v3) at (1.64,-0.335) {};
    \node[style=vertex_0] (v4) at (0.055,2.456) {};
    \node[style=vertex_2] (v5) at (-1.382,-0.43) {};
    \node[style=vertex_2] (v6) at (3.577,3.051) {};
    \node[style=vertex_0] (v7) at (2.14,0.165) {};
    \node[style=vertex_0] (v8) at (-0.445,1.018) {};
    \node[style=vertex_2] (v9) at (-1.882,-1.868) {};
    \node[style=vertex_2] (v10) at (3.077,1.614) {};
    \node[style=vertex_0] (v11) at (1.64,-1.272) {};
    \node[style=vertex_2] (v12) at (0.055,1.518) {};
    \node[style=vertex_0] (v13) at (-1.382,-1.368) {};
    \node[style=vertex_0] (v14) at (3.577,2.114) {};
    \node[style=vertex_2] (v15) at (2.14,-0.772) {};
    \node[style=vertex_0] (v16) at (0.493,1.956) {};
    \node[style=vertex_2] (v17) at (-0.945,-0.93) {};
    \node[style=vertex_2] (v18) at (4.015,2.551) {};
    \node[style=vertex_0] (v19) at (2.577,-0.335) {};
    \node[style=vertex_2] (v20) at (0.993,2.456) {};
    \node[style=vertex_0] (v21) at (-0.445,-0.43) {};
    \node[style=vertex_0] (v22) at (4.515,3.051) {};
    \node[style=vertex_2] (v23) at (3.077,0.165) {};
    \node[style=vertex_2] (v24) at (0.493,1.018) {};
    \node[style=vertex_0] (v25) at (-0.945,-1.868) {};
    \node[style=vertex_0] (v26) at (4.015,1.614) {};
    \node[style=vertex_2] (v27) at (2.577,-1.272) {};
    \node[style=vertex_0] (v28) at (0.993,1.518) {};
    \node[style=vertex_2] (v29) at (-0.445,-1.368) {};
    \node[style=vertex_2] (v30) at (4.515,2.114) {};
    \node[style=vertex_0] (v31) at (3.077,-0.772) {};
  \end{pgfonlayer}
  \begin{pgfonlayer}{background}
  \end{pgfonlayer}
  \begin{pgfonlayer}{edgelayer}
    \draw[style=edge_0] (v0) to (v16);
    \draw[style=edge_0] (v0) to (v8);
    \draw[style=edge_0] (v0) to (v4);
    \draw[style=edge_0] (v0) to (v2);
    \draw[style=edge_0] (v0) to (v1);
    \draw[style=edge_1] (v0) to (v31);
    \draw[style=edge_0] (v1) to (v17);
    \draw[style=edge_0] (v1) to (v9);
    \draw[style=edge_0] (v1) to (v5);
    \draw[style=edge_0] (v1) to (v3);
    \draw[style=edge_1] (v1) to (v30);
    \draw[style=edge_0] (v2) to (v18);
    \draw[style=edge_0] (v2) to (v10);
    \draw[style=edge_0] (v2) to (v6);
    \draw[style=edge_0] (v2) to (v3);
    \draw[style=edge_0] (v3) to (v19);
    \draw[style=edge_0] (v3) to (v11);
    \draw[style=edge_0] (v3) to (v7);
    \draw[style=edge_0] (v4) to (v20);
    \draw[style=edge_0] (v4) to (v12);
    \draw[style=edge_0] (v4) to (v6);
    \draw[style=edge_0] (v4) to (v5);
    \draw[style=edge_1] (v4) to (v27);
    \draw[style=edge_0] (v5) to (v21);
    \draw[style=edge_0] (v5) to (v13);
    \draw[style=edge_0] (v5) to (v7);
    \draw[style=edge_0] (v6) to (v22);
    \draw[style=edge_0] (v6) to (v14);
    \draw[style=edge_0] (v6) to (v7);
    \draw[style=edge_1] (v6) to (v25);
    \draw[style=edge_0] (v7) to (v23);
    \draw[style=edge_0] (v7) to (v15);
    \draw[style=edge_0] (v8) to (v24);
    \draw[style=edge_0] (v8) to (v12);
    \draw[style=edge_0] (v8) to (v10);
    \draw[style=edge_0] (v8) to (v9);
    \draw[style=edge_1] (v8) to (v23);
    \draw[style=edge_0] (v9) to (v25);
    \draw[style=edge_0] (v9) to (v13);
    \draw[style=edge_0] (v9) to (v11);
    \draw[style=edge_1] (v9) to (v22);
    \draw[style=edge_0] (v10) to (v26);
    \draw[style=edge_0] (v10) to (v14);
    \draw[style=edge_0] (v10) to (v11);
    \draw[style=edge_0] (v11) to (v27);
    \draw[style=edge_0] (v11) to (v15);
    \draw[style=edge_1] (v11) to (v20);
    \draw[style=edge_0] (v12) to (v28);
    \draw[style=edge_0] (v12) to (v14);
    \draw[style=edge_0] (v12) to (v13);
    \draw[style=edge_0] (v13) to (v29);
    \draw[style=edge_0] (v13) to (v15);
    \draw[style=edge_0] (v14) to (v30);
    \draw[style=edge_0] (v14) to (v15);
    \draw[style=edge_0] (v15) to (v31);
    \draw[style=edge_0] (v16) to (v24);
    \draw[style=edge_0] (v16) to (v20);
    \draw[style=edge_0] (v16) to (v18);
    \draw[style=edge_0] (v16) to (v17);
    \draw[style=edge_0] (v17) to (v25);
    \draw[style=edge_0] (v17) to (v21);
    \draw[style=edge_0] (v17) to (v19);
    \draw[style=edge_0] (v18) to (v26);
    \draw[style=edge_0] (v18) to (v22);
    \draw[style=edge_0] (v18) to (v19);
    \draw[style=edge_0] (v19) to (v27);
    \draw[style=edge_0] (v19) to (v23);
    \draw[style=edge_0] (v20) to (v28);
    \draw[style=edge_0] (v20) to (v22);
    \draw[style=edge_0] (v20) to (v21);
    \draw[style=edge_0] (v21) to (v29);
    \draw[style=edge_0] (v21) to (v23);
    \draw[style=edge_0] (v22) to (v30);
    \draw[style=edge_0] (v22) to (v23);
    \draw[style=edge_0] (v23) to (v31);
    \draw[style=edge_0] (v24) to (v28);
    \draw[style=edge_0] (v24) to (v26);
    \draw[style=edge_0] (v24) to (v25);
    \draw[style=edge_0] (v25) to (v29);
    \draw[style=edge_0] (v25) to (v27);
    \draw[style=edge_0] (v26) to (v30);
    \draw[style=edge_0] (v26) to (v27);
    \draw[style=edge_0] (v27) to (v31);
    \draw[style=edge_0] (v28) to (v30);
    \draw[style=edge_0] (v28) to (v29);
    \draw[style=edge_0] (v29) to (v31);
    \draw[style=edge_0] (v30) to (v31);
  \end{pgfonlayer}
\end{tikzpicture}

%% file: figures/S.tex
\pgfdeclarelayer{background}
\pgfdeclarelayer{edgelayer}
\pgfdeclarelayer{nodelayer}
\pgfsetlayers{background,edgelayer,nodelayer,main}

\definecolor{graphstyle0}{HTML}{0000ff}
\definecolor{graphstyle2}{HTML}{ff0000}
\tikzset{vertex_0/.style={circle, draw=black, fill=white, line width=0.14mm, minimum size=1.5mm, inner sep=0pt}}
\tikzset{edge_0/.style={draw=graphstyle0, line width=0.18mm, opacity=0.1, solid, fill=none}}
\tikzset{edge_1/.style={draw=graphstyle2, line width=0.28mm, opacity=1, dashed, fill=none}}

\begin{tikzpicture}[scale=1.1]
  \begin{pgfonlayer}{nodelayer}
    \node[style=vertex_0] (v0) at (-2.427,1.763) {};
    \node[style=vertex_0] (v1) at (2.427,-1.763) {};
    \node[style=vertex_0] (v2) at (-2.853,-0.927) {};
    \node[style=vertex_0] (v3) at (2.853,0.927) {};
    \node[style=vertex_0] (v4) at (-0.927,-2.853) {};
    \node[style=vertex_0] (v5) at (0.927,2.853) {};
    \node[style=vertex_0] (v6) at (-1.763,2.427) {};
    \node[style=vertex_0] (v7) at (1.763,-2.427) {};
    \node[style=vertex_0] (v8) at (-1.763,-2.427) {};
    \node[style=vertex_0] (v9) at (1.763,2.427) {};
    \node[style=vertex_0] (v10) at (-0.927,2.853) {};
    \node[style=vertex_0] (v11) at (0.927,-2.853) {};
    \node[style=vertex_0] (v12) at (-2.853,0.927) {};
    \node[style=vertex_0] (v13) at (2.853,-0.927) {};
    \node[style=vertex_0] (v14) at (-2.427,-1.763) {};
    \node[style=vertex_0] (v15) at (2.427,1.763) {};
  \end{pgfonlayer}
  \begin{pgfonlayer}{background}
  \end{pgfonlayer}
  \begin{pgfonlayer}{edgelayer}
    \draw[style=edge_0] (v0) to (v1);
    \draw[style=edge_0] (v0) to (v2);
    \draw[style=edge_0] (v0) to (v3);
    \draw[style=edge_0] (v0) to (v4);
    \draw[style=edge_0] (v0) to (v5);
    \draw[style=edge_0] (v0) to (v6);
    \draw[style=edge_1] (v0) to (v7);
    \draw[style=edge_0] (v0) to (v8);
    \draw[style=edge_0] (v0) to (v9);
    \draw[style=edge_0] (v0) to (v10);
    \draw[style=edge_1] (v0) to (v11);
    \draw[style=edge_0] (v0) to (v12);
    \draw[style=edge_1] (v0) to (v13);
    \draw[style=edge_1] (v0) to (v14);
    \draw[style=edge_1] (v0) to (v15);
    \draw[style=edge_0] (v1) to (v2);
    \draw[style=edge_0] (v1) to (v3);
    \draw[style=edge_0] (v1) to (v4);
    \draw[style=edge_0] (v1) to (v5);
    \draw[style=edge_1] (v1) to (v6);
    \draw[style=edge_0] (v1) to (v7);
    \draw[style=edge_0] (v1) to (v8);
    \draw[style=edge_0] (v1) to (v9);
    \draw[style=edge_1] (v1) to (v10);
    \draw[style=edge_0] (v1) to (v11);
    \draw[style=edge_1] (v1) to (v12);
    \draw[style=edge_0] (v1) to (v13);
    \draw[style=edge_1] (v1) to (v14);
    \draw[style=edge_1] (v1) to (v15);
    \draw[style=edge_0] (v2) to (v3);
    \draw[style=edge_0] (v2) to (v4);
    \draw[style=edge_1] (v2) to (v5);
    \draw[style=edge_0] (v2) to (v6);
    \draw[style=edge_0] (v2) to (v7);
    \draw[style=edge_0] (v2) to (v8);
    \draw[style=edge_1] (v2) to (v9);
    \draw[style=edge_0] (v2) to (v10);
    \draw[style=edge_0] (v2) to (v11);
    \draw[style=edge_1] (v2) to (v12);
    \draw[style=edge_1] (v2) to (v13);
    \draw[style=edge_0] (v2) to (v14);
    \draw[style=edge_1] (v2) to (v15);
    \draw[style=edge_1] (v3) to (v4);
    \draw[style=edge_0] (v3) to (v5);
    \draw[style=edge_0] (v3) to (v6);
    \draw[style=edge_0] (v3) to (v7);
    \draw[style=edge_1] (v3) to (v8);
    \draw[style=edge_0] (v3) to (v9);
    \draw[style=edge_0] (v3) to (v10);
    \draw[style=edge_0] (v3) to (v11);
    \draw[style=edge_1] (v3) to (v12);
    \draw[style=edge_1] (v3) to (v13);
    \draw[style=edge_1] (v3) to (v14);
    \draw[style=edge_0] (v3) to (v15);
    \draw[style=edge_0] (v4) to (v5);
    \draw[style=edge_0] (v4) to (v6);
    \draw[style=edge_0] (v4) to (v7);
    \draw[style=edge_0] (v4) to (v8);
    \draw[style=edge_1] (v4) to (v9);
    \draw[style=edge_1] (v4) to (v10);
    \draw[style=edge_1] (v4) to (v11);
    \draw[style=edge_0] (v4) to (v12);
    \draw[style=edge_0] (v4) to (v13);
    \draw[style=edge_0] (v4) to (v14);
    \draw[style=edge_1] (v4) to (v15);
    \draw[style=edge_0] (v5) to (v6);
    \draw[style=edge_0] (v5) to (v7);
    \draw[style=edge_1] (v5) to (v8);
    \draw[style=edge_0] (v5) to (v9);
    \draw[style=edge_1] (v5) to (v10);
    \draw[style=edge_1] (v5) to (v11);
    \draw[style=edge_0] (v5) to (v12);
    \draw[style=edge_0] (v5) to (v13);
    \draw[style=edge_1] (v5) to (v14);
    \draw[style=edge_0] (v5) to (v15);
    \draw[style=edge_0] (v6) to (v7);
    \draw[style=edge_1] (v6) to (v8);
    \draw[style=edge_1] (v6) to (v9);
    \draw[style=edge_0] (v6) to (v10);
    \draw[style=edge_1] (v6) to (v11);
    \draw[style=edge_0] (v6) to (v12);
    \draw[style=edge_1] (v6) to (v13);
    \draw[style=edge_0] (v6) to (v14);
    \draw[style=edge_0] (v6) to (v15);
    \draw[style=edge_1] (v7) to (v8);
    \draw[style=edge_1] (v7) to (v9);
    \draw[style=edge_1] (v7) to (v10);
    \draw[style=edge_0] (v7) to (v11);
    \draw[style=edge_1] (v7) to (v12);
    \draw[style=edge_0] (v7) to (v13);
    \draw[style=edge_0] (v7) to (v14);
    \draw[style=edge_0] (v7) to (v15);
    \draw[style=edge_0] (v8) to (v9);
    \draw[style=edge_0] (v8) to (v10);
    \draw[style=edge_0] (v8) to (v11);
    \draw[style=edge_0] (v8) to (v12);
    \draw[style=edge_0] (v8) to (v13);
    \draw[style=edge_0] (v8) to (v14);
    \draw[style=edge_1] (v8) to (v15);
    \draw[style=edge_0] (v9) to (v10);
    \draw[style=edge_0] (v9) to (v11);
    \draw[style=edge_0] (v9) to (v12);
    \draw[style=edge_0] (v9) to (v13);
    \draw[style=edge_1] (v9) to (v14);
    \draw[style=edge_0] (v9) to (v15);
    \draw[style=edge_0] (v10) to (v11);
    \draw[style=edge_0] (v10) to (v12);
    \draw[style=edge_1] (v10) to (v13);
    \draw[style=edge_0] (v10) to (v14);
    \draw[style=edge_0] (v10) to (v15);
    \draw[style=edge_1] (v11) to (v12);
    \draw[style=edge_0] (v11) to (v13);
    \draw[style=edge_0] (v11) to (v14);
    \draw[style=edge_0] (v11) to (v15);
    \draw[style=edge_0] (v12) to (v13);
    \draw[style=edge_0] (v12) to (v14);
    \draw[style=edge_0] (v12) to (v15);
    \draw[style=edge_0] (v13) to (v14);
    \draw[style=edge_0] (v13) to (v15);
    \draw[style=edge_0] (v14) to (v15);
  \end{pgfonlayer}
\end{tikzpicture}

%% file: figures/wagner.tex
\pgfdeclarelayer{background}
\pgfdeclarelayer{edgelayer}
\pgfdeclarelayer{nodelayer}
\pgfsetlayers{background,edgelayer,nodelayer,main}

\definecolor{graphstyle0}{HTML}{0000ff}
\definecolor{graphstyle3}{HTML}{ff0000}
\tikzset{vertex_label/.style={inner sep=0pt}}
\tikzset{vertex_0/.style={circle, draw=black, fill=white, line width=0.4pt, minimum size=2.35mm, inner sep=0pt}}
\tikzset{vertex_1/.style={draw=none, fill=none, draw=none, fill=none, line width=0mm, minimum size=0mm, inner sep=0pt}}
\tikzset{edge_0/.style={draw=graphstyle0, line width=1.2pt, opacity=1, solid, fill=none}}
\tikzset{edge_1/.style={draw=graphstyle3, line width=1.2pt, opacity=1, densely dashed, fill=none}}

\begin{tikzpicture}[scale=1]
  \begin{pgfonlayer}{nodelayer}
    \node[style=vertex_0] (v0) at (0,0.91) {};
    \node[style=vertex_1, vertex_label, text=black] (v1) at (0,1.25) {\scriptsize\texttt{000111}};
    \node[style=vertex_0] (v2) at (0.643,0.643) {};
    \node[style=vertex_1, vertex_label, text=black] (v3) at (1.17,0.97) {\scriptsize\texttt{001011}};
    \node[style=vertex_0] (v4) at (0.91,0) {};
    \node[style=vertex_1, vertex_label, text=black] (v5) at (1.48,-0.24) {\scriptsize\texttt{001101}};
    \node[style=vertex_0] (v6) at (0.643,-0.643) {};
    \node[style=vertex_1, vertex_label, text=black] (v7) at (1.17,-0.97) {\scriptsize\texttt{010101}};
    \node[style=vertex_0] (v8) at (0,-0.91) {};
    \node[style=vertex_1, vertex_label, text=black] (v9) at (0,-1.25) {\scriptsize\texttt{010011}};
    \node[style=vertex_0] (v10) at (-0.643,-0.643) {};
    \node[style=vertex_1, vertex_label, text=black] (v11) at (-1.17,-0.97) {\scriptsize\texttt{011001}};
    \node[style=vertex_0] (v12) at (-0.91,0) {};
    \node[style=vertex_1, vertex_label, text=black] (v13) at (-1.48,0.24) {\scriptsize\texttt{011100}};
    \node[style=vertex_0] (v14) at (-0.643,0.643) {};
    \node[style=vertex_1, vertex_label, text=black] (v15) at (-1.17,0.97) {\scriptsize\texttt{010110}};
    \node[style=vertex_0] (v16) at (4.02,0.91) {};
    \node[style=vertex_1, vertex_label, text=black] (v17) at (4.02,1.25) {\scriptsize\texttt{000111}};
    \node[style=vertex_0] (v18) at (4.663,0.643) {};
    \node[style=vertex_1, vertex_label, text=black] (v19) at (5.19,0.97) {\scriptsize\texttt{001011}};
    \node[style=vertex_0] (v20) at (4.93,0) {};
    \node[style=vertex_1, vertex_label, text=black] (v21) at (5.5,-0.24) {\scriptsize\texttt{001101}};
    \node[style=vertex_0] (v22) at (4.663,-0.643) {};
    \node[style=vertex_1, vertex_label, text=black] (v23) at (5.19,-0.97) {\scriptsize\texttt{010101}};
    \node[style=vertex_0] (v24) at (4.02,-0.91) {};
    \node[style=vertex_1, vertex_label, text=black] (v25) at (4.02,-1.25) {\scriptsize\texttt{011001}};
    \node[style=vertex_0] (v26) at (3.377,-0.643) {};
    \node[style=vertex_1, vertex_label, text=black] (v27) at (2.85,-0.97) {\scriptsize\texttt{011010}};
    \node[style=vertex_0] (v28) at (3.11,0) {};
    \node[style=vertex_1, vertex_label, text=black] (v29) at (2.54,0.24) {\scriptsize\texttt{001110}};
    \node[style=vertex_0] (v30) at (3.377,0.643) {};
    \node[style=vertex_1, vertex_label, text=black] (v31) at (2.85,0.97) {\scriptsize\texttt{010110}};
    \node[style=vertex_0] (v32) at (8.04,0.91) {};
    \node[style=vertex_1, vertex_label, text=black] (v33) at (8.04,1.25) {\scriptsize\texttt{000111}};
    \node[style=vertex_0] (v34) at (8.683,0.643) {};
    \node[style=vertex_1, vertex_label, text=black] (v35) at (9.21,0.97) {\scriptsize\texttt{001011}};
    \node[style=vertex_0] (v36) at (8.95,0) {};
    \node[style=vertex_1, vertex_label, text=black] (v37) at (9.52,-0.24) {\scriptsize\texttt{001101}};
    \node[style=vertex_0] (v38) at (8.683,-0.643) {};
    \node[style=vertex_1, vertex_label, text=black] (v39) at (9.21,-0.97) {\scriptsize\texttt{010101}};
    \node[style=vertex_0] (v40) at (8.04,-0.91) {};
    \node[style=vertex_1, vertex_label, text=black] (v41) at (8.04,-1.25) {\scriptsize\texttt{010011}};
    \node[style=vertex_0] (v42) at (7.397,-0.643) {};
    \node[style=vertex_1, vertex_label, text=black] (v43) at (6.87,-0.97) {\scriptsize\texttt{011001}};
    \node[style=vertex_0] (v44) at (7.13,0) {};
    \node[style=vertex_1, vertex_label, text=black] (v45) at (6.56,0.24) {\scriptsize\texttt{101001}};
    \node[style=vertex_0] (v46) at (7.397,0.643) {};
    \node[style=vertex_1, vertex_label, text=black] (v47) at (6.87,0.97) {\scriptsize\texttt{110001}};
    \node[style=vertex_0] (v48) at (12.06,0.91) {};
    \node[style=vertex_1, vertex_label, text=black] (v49) at (12.06,1.25) {\scriptsize\texttt{000111}};
    \node[style=vertex_0] (v50) at (12.703,0.643) {};
    \node[style=vertex_1, vertex_label, text=black] (v51) at (13.23,0.97) {\scriptsize\texttt{001011}};
    \node[style=vertex_0] (v52) at (12.97,0) {};
    \node[style=vertex_1, vertex_label, text=black] (v53) at (13.54,-0.24) {\scriptsize\texttt{001101}};
    \node[style=vertex_0] (v54) at (12.703,-0.643) {};
    \node[style=vertex_1, vertex_label, text=black] (v55) at (13.23,-0.97) {\scriptsize\texttt{010101}};
    \node[style=vertex_0] (v56) at (12.06,-0.91) {};
    \node[style=vertex_1, vertex_label, text=black] (v57) at (12.06,-1.25) {\scriptsize\texttt{011001}};
    \node[style=vertex_0] (v58) at (11.417,-0.643) {};
    \node[style=vertex_1, vertex_label, text=black] (v59) at (10.89,-0.97) {\scriptsize\texttt{011100}};
    \node[style=vertex_0] (v60) at (11.15,0) {};
    \node[style=vertex_1, vertex_label, text=black] (v61) at (10.58,0.24) {\scriptsize\texttt{001110}};
    \node[style=vertex_0] (v62) at (11.417,0.643) {};
    \node[style=vertex_1, vertex_label, text=black] (v63) at (10.89,0.97) {\scriptsize\texttt{010110}};
    \node[style=vertex_0] (v64) at (0,-2.57) {};
    \node[style=vertex_1, vertex_label, text=black] (v65) at (0,-2.23) {\scriptsize\texttt{000111}};
    \node[style=vertex_0] (v66) at (0.643,-2.837) {};
    \node[style=vertex_1, vertex_label, text=black] (v67) at (1.17,-2.51) {\scriptsize\texttt{001011}};
    \node[style=vertex_0] (v68) at (0.91,-3.48) {};
    \node[style=vertex_1, vertex_label, text=black] (v69) at (1.48,-3.72) {\scriptsize\texttt{001101}};
    \node[style=vertex_0] (v70) at (0.643,-4.123) {};
    \node[style=vertex_1, vertex_label, text=black] (v71) at (1.17,-4.45) {\scriptsize\texttt{010101}};
    \node[style=vertex_0] (v72) at (0,-4.39) {};
    \node[style=vertex_1, vertex_label, text=black] (v73) at (0,-4.73) {\scriptsize\texttt{011001}};
    \node[style=vertex_0] (v74) at (-0.643,-4.123) {};
    \node[style=vertex_1, vertex_label, text=black] (v75) at (-1.17,-4.45) {\scriptsize\texttt{010011}};
    \node[style=vertex_0] (v76) at (-0.91,-3.48) {};
    \node[style=vertex_1, vertex_label, text=black] (v77) at (-1.48,-3.24) {\scriptsize\texttt{011010}};
    \node[style=vertex_0] (v78) at (-0.643,-2.837) {};
    \node[style=vertex_1, vertex_label, text=black] (v79) at (-1.17,-2.51) {\scriptsize\texttt{010110}};
    \node[style=vertex_0] (v80) at (4.02,-2.57) {};
    \node[style=vertex_1, vertex_label, text=black] (v81) at (4.02,-2.23) {\scriptsize\texttt{000111}};
    \node[style=vertex_0] (v82) at (4.663,-2.837) {};
    \node[style=vertex_1, vertex_label, text=black] (v83) at (5.19,-2.51) {\scriptsize\texttt{001011}};
    \node[style=vertex_0] (v84) at (4.93,-3.48) {};
    \node[style=vertex_1, vertex_label, text=black] (v85) at (5.5,-3.72) {\scriptsize\texttt{001101}};
    \node[style=vertex_0] (v86) at (4.663,-4.123) {};
    \node[style=vertex_1, vertex_label, text=black] (v87) at (5.19,-4.45) {\scriptsize\texttt{010101}};
    \node[style=vertex_0] (v88) at (4.02,-4.39) {};
    \node[style=vertex_1, vertex_label, text=black] (v89) at (4.02,-4.73) {\scriptsize\texttt{010011}};
    \node[style=vertex_0] (v90) at (3.377,-4.123) {};
    \node[style=vertex_1, vertex_label, text=black] (v91) at (2.85,-4.45) {\scriptsize\texttt{010110}};
    \node[style=vertex_0] (v92) at (3.11,-3.48) {};
    \node[style=vertex_1, vertex_label, text=black] (v93) at (2.54,-3.24) {\scriptsize\texttt{001110}};
    \node[style=vertex_0] (v94) at (3.377,-2.837) {};
    \node[style=vertex_1, vertex_label, text=black] (v95) at (2.85,-2.51) {\scriptsize\texttt{011100}};
    \node[style=vertex_0] (v96) at (8.04,-2.57) {};
    \node[style=vertex_1, vertex_label, text=black] (v97) at (8.04,-2.23) {\scriptsize\texttt{000111}};
    \node[style=vertex_0] (v98) at (8.683,-2.837) {};
    \node[style=vertex_1, vertex_label, text=black] (v99) at (9.21,-2.51) {\scriptsize\texttt{001011}};
    \node[style=vertex_0] (v100) at (8.95,-3.48) {};
    \node[style=vertex_1, vertex_label, text=black] (v101) at (9.52,-3.72) {\scriptsize\texttt{001101}};
    \node[style=vertex_0] (v102) at (8.683,-4.123) {};
    \node[style=vertex_1, vertex_label, text=black] (v103) at (9.21,-4.45) {\scriptsize\texttt{010101}};
    \node[style=vertex_0] (v104) at (8.04,-4.39) {};
    \node[style=vertex_1, vertex_label, text=black] (v105) at (8.04,-4.73) {\scriptsize\texttt{011001}};
    \node[style=vertex_0] (v106) at (7.397,-4.123) {};
    \node[style=vertex_1, vertex_label, text=black] (v107) at (6.87,-4.45) {\scriptsize\texttt{011100}};
    \node[style=vertex_0] (v108) at (7.13,-3.48) {};
    \node[style=vertex_1, vertex_label, text=black] (v109) at (6.56,-3.24) {\scriptsize\texttt{010110}};
    \node[style=vertex_0] (v110) at (7.397,-2.837) {};
    \node[style=vertex_1, vertex_label, text=black] (v111) at (6.87,-2.51) {\scriptsize\texttt{010011}};
    \node[style=vertex_0] (v112) at (12.06,-2.57) {};
    \node[style=vertex_1, vertex_label, text=black] (v113) at (12.06,-2.23) {\scriptsize\texttt{000111}};
    \node[style=vertex_0] (v114) at (12.703,-2.837) {};
    \node[style=vertex_1, vertex_label, text=black] (v115) at (13.23,-2.51) {\scriptsize\texttt{001011}};
    \node[style=vertex_0] (v116) at (12.97,-3.48) {};
    \node[style=vertex_1, vertex_label, text=black] (v117) at (13.54,-3.72) {\scriptsize\texttt{001101}};
    \node[style=vertex_0] (v118) at (12.703,-4.123) {};
    \node[style=vertex_1, vertex_label, text=black] (v119) at (13.23,-4.45) {\scriptsize\texttt{010101}};
    \node[style=vertex_0] (v120) at (12.06,-4.39) {};
    \node[style=vertex_1, vertex_label, text=black] (v121) at (12.06,-4.73) {\scriptsize\texttt{011001}};
    \node[style=vertex_0] (v122) at (11.417,-4.123) {};
    \node[style=vertex_1, vertex_label, text=black] (v123) at (10.89,-4.45) {\scriptsize\texttt{011100}};
    \node[style=vertex_0] (v124) at (11.15,-3.48) {};
    \node[style=vertex_1, vertex_label, text=black] (v125) at (10.58,-3.24) {\scriptsize\texttt{010110}};
    \node[style=vertex_0] (v126) at (11.417,-2.837) {};
    \node[style=vertex_1, vertex_label, text=black] (v127) at (10.89,-2.51) {\scriptsize\texttt{001110}};
  \end{pgfonlayer}
  \begin{pgfonlayer}{background}
  \end{pgfonlayer}
  \begin{pgfonlayer}{edgelayer}
    \draw[style=edge_0] (v0) to (v2);
    \draw[style=edge_0] (v0) to (v14);
    \draw[style=edge_0] (v0) to (v8);
    \draw[style=edge_0] (v2) to (v4);
    \draw[style=edge_0] (v2) to (v10);
    \draw[style=edge_0] (v4) to (v6);
    \draw[style=edge_0] (v4) to (v12);
    \draw[style=edge_0] (v6) to (v8);
    \draw[style=edge_0] (v6) to (v14);
    \draw[style=edge_0] (v8) to (v10);
    \draw[style=edge_0] (v10) to (v12);
    \draw[style=edge_0] (v12) to (v14);
    \draw[style=edge_0] (v16) to (v18);
    \draw[style=edge_0] (v16) to (v30);
    \draw[style=edge_1] (v16) to (v24);
    \draw[style=edge_0] (v18) to (v20);
    \draw[style=edge_0] (v18) to (v26);
    \draw[style=edge_0] (v20) to (v22);
    \draw[style=edge_0] (v20) to (v28);
    \draw[style=edge_0] (v22) to (v24);
    \draw[style=edge_0] (v22) to (v30);
    \draw[style=edge_0] (v24) to (v26);
    \draw[style=edge_0] (v26) to (v28);
    \draw[style=edge_0] (v28) to (v30);
    \draw[style=edge_0] (v32) to (v34);
    \draw[style=edge_1] (v32) to (v46);
    \draw[style=edge_0] (v32) to (v40);
    \draw[style=edge_0] (v34) to (v36);
    \draw[style=edge_0] (v34) to (v42);
    \draw[style=edge_0] (v36) to (v38);
    \draw[style=edge_0] (v36) to (v44);
    \draw[style=edge_0] (v38) to (v40);
    \draw[style=edge_0] (v38) to (v46);
    \draw[style=edge_0] (v40) to (v42);
    \draw[style=edge_0] (v42) to (v44);
    \draw[style=edge_0] (v44) to (v46);
    \draw[style=edge_0] (v48) to (v50);
    \draw[style=edge_0] (v48) to (v62);
    \draw[style=edge_1] (v48) to (v56);
    \draw[style=edge_0] (v50) to (v52);
    \draw[style=edge_1] (v50) to (v58);
    \draw[style=edge_0] (v52) to (v54);
    \draw[style=edge_0] (v52) to (v60);
    \draw[style=edge_0] (v54) to (v56);
    \draw[style=edge_0] (v54) to (v62);
    \draw[style=edge_0] (v56) to (v58);
    \draw[style=edge_0] (v58) to (v60);
    \draw[style=edge_0] (v60) to (v62);
    \draw[style=edge_0] (v64) to (v66);
    \draw[style=edge_0] (v64) to (v78);
    \draw[style=edge_1] (v64) to (v72);
    \draw[style=edge_0] (v66) to (v68);
    \draw[style=edge_0] (v66) to (v74);
    \draw[style=edge_0] (v68) to (v70);
    \draw[style=edge_1] (v68) to (v76);
    \draw[style=edge_0] (v70) to (v72);
    \draw[style=edge_0] (v70) to (v78);
    \draw[style=edge_0] (v72) to (v74);
    \draw[style=edge_0] (v74) to (v76);
    \draw[style=edge_0] (v76) to (v78);
    \draw[style=edge_0] (v80) to (v82);
    \draw[style=edge_1] (v80) to (v94);
    \draw[style=edge_0] (v80) to (v88);
    \draw[style=edge_0] (v82) to (v84);
    \draw[style=edge_1] (v82) to (v90);
    \draw[style=edge_0] (v84) to (v86);
    \draw[style=edge_0] (v84) to (v92);
    \draw[style=edge_0] (v86) to (v88);
    \draw[style=edge_0] (v86) to (v94);
    \draw[style=edge_0] (v88) to (v90);
    \draw[style=edge_0] (v90) to (v92);
    \draw[style=edge_0] (v92) to (v94);
    \draw[style=edge_0] (v96) to (v98);
    \draw[style=edge_0] (v96) to (v110);
    \draw[style=edge_1] (v96) to (v104);
    \draw[style=edge_0] (v98) to (v100);
    \draw[style=edge_1] (v98) to (v106);
    \draw[style=edge_0] (v100) to (v102);
    \draw[style=edge_1] (v100) to (v108);
    \draw[style=edge_0] (v102) to (v104);
    \draw[style=edge_0] (v102) to (v110);
    \draw[style=edge_0] (v104) to (v106);
    \draw[style=edge_0] (v106) to (v108);
    \draw[style=edge_0] (v108) to (v110);
    \draw[style=edge_0] (v112) to (v114);
    \draw[style=edge_0] (v112) to (v126);
    \draw[style=edge_1] (v112) to (v120);
    \draw[style=edge_0] (v114) to (v116);
    \draw[style=edge_1] (v114) to (v122);
    \draw[style=edge_0] (v116) to (v118);
    \draw[style=edge_1] (v116) to (v124);
    \draw[style=edge_0] (v118) to (v120);
    \draw[style=edge_1] (v118) to (v126);
    \draw[style=edge_0] (v120) to (v122);
    \draw[style=edge_0] (v122) to (v124);
    \draw[style=edge_0] (v124) to (v126);
  \end{pgfonlayer}
\end{tikzpicture}